\documentclass{article}
\usepackage{amsmath,amssymb,amsthm,hyperref}
\usepackage[margin=1.0in]{geometry}
\usepackage{sansmath}
\usepackage[T1]{fontenc}
\usepackage[utf8]{inputenc}
\usepackage[LGR,T1]{fontenc}
\DeclareMathAlphabet{\mathsfgr}{LGR}{cmss}{m}{n}
\newcommand{\sfphi}{\mathsfgr{f}}
\newtheorem{Remark}{Remark}[section]
\newtheorem{Theorem}{Theorem}[section]
\newtheorem{Lemma}{Lemma}[section]
\newtheorem{Definition}{Definition}[section]
\DeclareMathOperator{\divv}{div}
\numberwithin{equation}{section}
\newcommand{\D}{\mathcal D}
\newcommand{\B}{\mathcal B}
\newcommand{\I}{\mathsf I}
\newcommand{\DD}{\mathbb D}
\newcommand{\TT}{\mathbb T}
\newcommand{\R}{\mathscr R}
\usepackage{mathrsfs}
\title{Maximal Regularity for the Motion of a Rigid Body
of Arbitrary Shape in a Navier--Stokes Liquid}\author{Giovanni P. Galdi\thanks{Departmnent of Mechanical Engineering and Materials Science, University of Pittsburgh, Pittsburgh USA; e-mail: galdi@pitt.edu}\ \ \ \&\ \ Marija Prša\thanks{Department of Mathematics, Faculty of Mechanical Engineering and Naval Architecture, University of Zagreb, Zagreb, Croatia; e-mail:marija.prsa@fsb.unizg.hr}}
\begin{document}
\maketitle
\begin{abstract}
We investigate maximal  regularity of
very weak solutions, ${\sf u}:=(u,\xi,\omega)$, to the equations governing the
motion of a rigid body $\mathcal B$ in an otherwise
unbounded Navier--Stokes liquid $\mathcal L$, under
the action of prescribed forces and torques.  We first prove existence and regularity for the associated linearized problem when $u$ satisfies the classical Prodi--Serrin condition. By means of density and duality arguments, we then show that  ${\sf u}$ coincides with the strong solution to the linearized problem. A rotation-equivariant right inverse of the divergence is used to deal with the unbounded rotational term in the density argument. 
\end{abstract}
\section{Introduction}

Consider a rigid body $\B$ of arbitrary shape moving under the
action of prescribed forces and torques in an unbounded
Navier--Stokes liquid $\mathcal L$, quiescent at infinity.
We describe the motion of the coupled system $\B\cup\mathcal L$
in a frame attached to $\B$, with its origin at the center
of mass of the body. In this frame, the domain occupied by
the liquid is time independent and given by
$\D:=\mathbb R^3\setminus\B$. We denote by $u$ the velocity
field of the liquid and by $\xi$ and $\omega$ the translational
and angular velocities of $\B$, respectively, so that the
rigid velocity field is given by
$$
V(x,t)=\xi(t)+\omega(t)\times x.
$$

The problem of existence of solutions to the initial-value
problem associated with the equations governing the motion
of the coupled system $\B\cup\mathcal L$ in different
regularity classes has been the object of several works.
The first contribution is due to Serre \cite{Serre1987},
who proved the existence of global weak solutions in the
sense of Leray and Hopf, namely, weak solutions satisfying
the energy inequality and belonging to the class
\begin{equation}\label{LH}
u\in L^\infty(0,T;L^2(\D))\cap L^2(0,T;W^{1,2}(\D)),
\qquad \xi,\omega\in L^\infty(0,T),
\end{equation}
for any $T>0$.

Concerning more regular solutions, the first result was given
in \cite{Ana+Galdi_2002}, where, for a body of arbitrary shape
and data of arbitrary size in a suitable class, local existence
of strong solutions in the sense of Prodi and Ladyzhenskaya
was established. Successively, Cumsille and Takahashi
\cite{CT2008} proved local existence and uniqueness of strong
solutions and, for sufficiently small data, their global
existence. By a different approach, based on a global
transformation of coordinates rather than the localized one
employed in \cite{CT2008}, global existence of strong solutions
was also shown in \cite{Galdi2023}, under the assumption that
the initial data and the $L^2$-norms in time of the prescribed
force and torque are sufficiently small. The theory of strong
solutions was further developed in \cite{GGH2013} in the $L^p$
setting.

The question we wish to address here is of a different nature.
In fact, rather than constructing strong solutions, we are
interested in finding conditions under which a given very weak
solution enjoys the regularity properties of a strong solution.
By a very weak solution we mean a triple $(u,\xi,\omega)$ that
satisfies the equations governing the motion of the coupled system,
along with the relevant initial and boundary conditions, in the
distributional sense specified below. In contrast to \eqref{LH},
the basic regularity requirements are merely
$$
u\in L^2(0,T;L^2(\D)),\qquad
\xi,\omega\in L^2(0,T).
$$
Thus, unlike a weak solution in the sense of Leray and Hopf,
a very weak solution need not possess weak spatial derivatives
represented by locally integrable functions. Nor is it required
to satisfy the energy inequality.

As is well known, for the classical Navier--Stokes problem
in a fixed spatial domain, a Leray--Hopf solution is regular
if its velocity field $u$ satisfies the classical Prodi--Serrin
condition
\begin{equation}\label{PS}
u\in L^r(0,T;L^s(\D)),\qquad
{2\over r}+{3\over s}=1,\qquad 3<s\leq\infty.
\end{equation}
Actually, the requirement that the solution belongs
{\it a priori} to the Leray--Hopf class can be dispensed with
in certain settings. In this regard, we refer to the work of
Fabes, Jones and Rivi\`ere \cite{Fabes_Jones_Riviere} and to
\cite{Galdi20191}, where a different approach based on a
duality argument is employed.

It is then natural to ask whether the Prodi--Serrin
condition continues to ensure regularity when the
liquid interacts with a moving rigid body. In recent
years, this question has been investigated by Muha,
Ne\v{c}asov\'a and Rado\v{s}evi\'c \cite{MNR2024} and by
Maity and Takahashi \cite{MT2025} in the case where the
body--liquid system occupies a bounded domain. The case
of an unbounded liquid was studied in \cite{MT2024} under
the assumption that $\B$ is a ball. In the latter case,
the authors show, in particular, that \eqref{PS} implies
smoothness of the solution at positive times, up to the
boundary of the body.

The main objective of this paper is twofold: to remove
the restriction on the shape of $\B$ in the case of an
unbounded liquid, and to establish maximal regularity
without assuming {\it a priori} that the solution belongs
to the classical Leray--Hopf class \eqref{LH}.

It should be emphasized that the restriction on the shape
of the body is of considerable significance from a
mathematical viewpoint. In fact, when $\B$ is a ball, its
rotation does not change the spatial domain occupied by the
liquid. Thus, the equations can be referred to a fixed
spatial domain by means of a mere translation of coordinates.
For a body of arbitrary shape, on the other hand, if we
refer the equations to a frame attached to the body, we
have to deal with the additional terms
$$
\R_\omega u:=(\omega\times x)\cdot\nabla u-\omega\times u.
$$
The first of these terms, in particular, constitutes a
serious difficulty in the analysis of the relevant equations,
due to the unboundedness of its coefficient with respect to
$x$.

More precisely, we show that if the boundary of $\B$ is
of class $C^2$ and the prescribed force $F$ and torque $M$
belong to $L^2(0,T)$, then any very weak solution with
compatible initial data of finite energy and satisfying the
Prodi--Serrin condition \eqref{PS}\footnote{The additional
local integrability requirement
$u\in L^2(0,T;L^{12/5}(\D_R))$ for every sufficiently large $R$,
where $\D_R:=\D\cap B_R$ and $B_R$ is the ball of radius $R$
centered at the origin, made in the definition of very weak
solutions below, is automatically satisfied under the
Prodi--Serrin condition.}
enjoys, for each $\tau\in(0,T)$, the regularity properties
$$
\begin{gathered}
u\in L^\infty(\tau,T;W^{1,2}(\D))
\cap L^2(\tau,T;W^{2,2}(\D)),\\
\nabla p,\ \partial_t u-\R_\omega u
\in L^2(\tau,T;L^2(\D)),\\
\xi,\omega\in W^{1,2}(\tau,T),
\end{gathered}
$$
for a suitable pressure field $p$. If the initial velocity
field belongs to $W^{1,2}(\D)$ and satisfies the relevant
compatibility conditions, we may take $\tau=0$. Thus, we
obtain maximal regularity in the $L^2$ setting, with the
condition that we establish square integrability of the
combination $\partial_t u-\R_\omega u$ over the entire
spatial domain, whereas square integrability of the ordinary
time derivative $\partial_t u$ is established only locally
with respect to space. We shall confine ourselves here to
this degree of regularity, which is also consistent with
the regularity assumptions on the data and on the boundary
of the body. The question of higher-order regularity, under
appropriate additional assumptions, will be the objective
of future work.

The proof consists essentially of two steps. First, using
the invading domains technique of \cite{Ana+Galdi_2002}, we
establish existence and maximal regularity for a suitable
linearization of the original problem, under the
Prodi--Serrin condition on the prescribed fluid velocity,
without assuming its energy regularity. A crucial point
is to obtain the required estimates uniformly with respect
to the size of the invading domains, in spite of the
presence of the unbounded rotational term. This is
accomplished by decomposing the rotational operator into
a first-order differential operator that maps admissible
velocity fields into solenoidal fields with zero boundary
values, and a remainder whose coefficients are bounded
with respect to $x$ and supported in a fixed bounded
region of $\D$.

Next, following an approach analogous to that employed
in \cite{Galdi2019}, we prove, by means of density and duality arguments,
uniqueness of distributional solutions to the linearized
problem. To this end, we employ the regularity result
established in the first step, which, upon reversal of
time, is also applicable to the associated adjoint problem.
In order to show that solutions to the latter problem can
be used as test functions in the distributional formulation,
we prove a suitable density result. The main ingredient
in its proof is the construction, on a spherical annulus,
of solutions to the divergence equation in a manner
compatible with rotations. Uniqueness then allows us to
identify the strong solution to the linearized problem
with the given very weak solution to the original
nonlinear problem.
\par
The paper is organized as follows. In Section 2, we formulate
the governing equations, while in Section 3 we introduce
the functional setting and recall some preliminary results.
Section 4 is devoted to the existence and maximal
regularity of solutions to the linearized problem.
In Section 5, we establish the density result needed
in the duality argument. Finally, in Section 6, we give
the precise definition of very weak solutions and prove
our main regularity theorem.
\section{Governing equations}
Consider a smooth rigid body $\B$ of arbitrary shape (i.e. the closure of a simply connected bounded domain of $\mathbb R^3$) moving under  prescribed force $F$ and torque $M$ in a Navier--Stokes liquid $\mathcal L$ occupying the exterior domain $\D=\mathbb R^3\setminus\overline{\B}$.   We assume that $\mathcal L$ is quiescent at large distances from $\mathcal B$.  Thus, in a frame attached to the body, the equations of motion of the coupled system $\B\cup\mathcal L$ read (see \cite{Motion of a rigid body_Galdi})
\begin{equation}\label{the_model}
\left\{\begin{aligned}
\partial_t u&=\divv\TT(u,p)-(u-V)\cdot\nabla u-\omega\times u&&\text{in }\D,\\
\divv u&=0&&\text{in }\D,\\
u|_\Sigma&=V,\qquad u\to0\quad\text{as }|x|\to\infty,\\
m\dot\xi+m\omega\times\xi+\int_\Sigma\TT(u,p)\cdot n\,dS&=F,\\
\I\dot\omega+\omega\times(\I\cdot\omega)+\int_\Sigma x\times\TT(u,p)\cdot n\,dS&=M,\\
(u,\xi,\omega)(0)&=(u_0,\xi_0,\omega_0).
\end{aligned}\right.
\end{equation}
Here $u,p$ are velocity and pressure fields of $\cal L$, respectively, the latter being divided by the constant density $\rho$ of the liquid. Moreover, $V(x,t)=\xi(t)+\omega(t)\times x$, where $\xi$ and $\omega$ denote, in the order, the velocity of the center of mass of $\cal B$ and angular velocity, respectively. Also
$$\TT(u,p)=2\nu\DD(u)-p\mathbb I,\qquad \DD(u)=\tfrac12(\nabla u+\nabla u^\top),$$
with $\nu>0$ kinematic viscosity, represents the Cauchy stress tensor. 
Furthermore, $m$ and $\I$ are the mass and the positive definite inertia tensor of the body divided by the density of the liquid and, finally,  $n$ is the outward unit normal at $\Sigma:=\partial\B$ to the fluid domain. 

\section{Functional setting and preliminary results}
We use the usual notation for Lebesgue and Sobolev spaces, omitting the domain in norms whenever no confusion arises.  The scalar product in $L^2(\D)$ is denoted by $(\cdot,\cdot)$.  Bochner spaces $L^q(I;X)$, $q\in [1,\infty]$, with $I\subset \mathbb R$ an interval and $X$ a real Banach space, will be occasionally denoted by $L^q(X)$, if confusion does not arise.
\par  
With the origin of coordinates in $\B$, we set 
$$
B_R=\{x:|x|<R\},\ \  \D_R=\D\cap B_R\,, \ \ R>R_*:=2\operatorname{diam}\B\,,
$$  
and for $t_1,t_2\ge 0$, $t_2>t_1$, 
$$
\D_{t_1,t_2}=\D\times(t_1,t_2), \ \ \D_T=\D_{0,T}.
$$ 
For a field $v$ with rigid trace $\bar{v}:=v_1+v_2\times x$ we identify $v$ with the triple ${\sf v}=(v,v_1,v_2)$ and set
$$
\mathcal C(\D):=\left\{{\sf v}: \, v\in C_0^\infty(\mathbb R^3)\,;\  \divv v=0; \ {\sf v}=v_1+v_2\times x \ \text{in a neighborhood of } \Sigma
\right\}\,.
$$ 
Let $\mathcal H(\D)$ be the closure of $\cal C(\cal D)$ in the norm induced by the scalar product
$$({\sf v},{\sf z})_{\mathcal H}=(v,z)+mv_1\cdot z_1+(\I v_2)\cdot z_2.
$$
Likewise, we denote by $\cal V(\cal D)$ be the closure of $\cal C(\cal D)$ in the norm
$$\|{\sf v}\|_{\mathcal V}^2=\|{\sf v}\|_{\mathcal H}^2+2\nu\|\DD(v)\|_2^2\,.
$$
The following characterizations  hold \cite{Ana+Galdi_2002,Motion of a rigid body_Galdi}
$$
{\cal H}({\cal D})=\left\{{\sf v}: \, v\in L^2(\Omega);\ \divv v=0\,; \ (v-\bar{v})\cdot n|_\Sigma=0\right\}\,,\ \ 
\mathcal V(\D):=\left\{{\sf v}: \, v\in W^{1,2}(\D)\,;\  \divv v=0
\right\}\,.
$$ 
By Korn's identity, and trace and  Sobolev inequalities one can show \cite{Motion of a rigid body_Galdi}
\begin{equation}\label{korn}
|v_1|+|v_2|+\|\nabla v\|_2+\|v\|_6\le C\|\DD(v)\|_2, \  \ {\sf v}\in{\cal V}(\D),
\end{equation}
with a constant $C>0$ depending only on $\cal D$.
\par
The corresponding local spaces on $\D_R$ are similarly defined by imposing in addition on $\partial B_R$ zero trace in $\mathcal V(\D_R)$ and zero normal component in $\mathcal H(\D_R)$. In particular, \eqref{korn} continue to hold in $\mathcal V(\D_R)$, with $C$ independent of $R$ \cite{Motion of a rigid body_Galdi}.
\par
We shall also use the space
$$
\mathcal L(\D_R):=L^2(\D_R)\times\mathbb R^6,
$$
endowed with the same scalar product as $\mathcal H(\D_R)$.
Setting
$$
\mathcal G(\D_R):=
\left\{
{\sf v}\in\mathcal L(\D_R):
\begin{array}{l}
\text{there exists }q\in W^{1,2}(\D_R)
\text{ such that}\\[2pt]
\displaystyle
v=\nabla q,\quad
v_1=-m^{-1}\int_\Sigma qn\,dS,\quad
v_2=-\I^{-1}\cdot\int_\Sigma q\,x\times n\,dS
\end{array}
\right\},
$$
we have the following orthogonal generalized Helmholtz decomposition
(see \cite{GaSiIn}[Lemma 2.3]):
\begin{equation}
\mathcal L(\D_R)=
\mathcal H(\D_R)\oplus\mathcal G(\D_R).\label{hel}
\end{equation}
We shall denote by $P_R$ the orthogonal projection of
$\mathcal L(\D_R)$ onto $\mathcal H(\D_R)$.
In particular,
$$
\|P_R{\sf v}\|_{\mathcal H}
\le \|{\sf v}\|_{\mathcal L},
\qquad {\sf v}\in\mathcal L(\D_R).
$$
\par
We next recall the stationary Stokes estimate used in the invading-domain method of \cite{Ana+Galdi_2002}. Consider the continuous, symmetric bilinear form on
$\mathcal V(\D_R)\times\mathcal V(\D_R)$ defined by
$$
a_R({\sf v},{\sf z}):=2\nu(\DD(v),\DD(z))_{\D_R}.
$$
By virtue of Korn's inequality and Poincar\'e's inequality,
$a_R$ is coercive on $\mathcal V(\D_R)$. Thus, there is a
positive self-adjoint operator $A_R$ in $\mathcal H(\D_R)$
associated with $a_R$. More precisely, its domain is given by
$$
D(A_R):=\left\{
{\sf v}\in\mathcal V(\D_R):
\mbox{ there exists } {\sf f}\in\mathcal H(\D_R)
\mbox{ such that }
a_R({\sf v},{\sf z})=({\sf f},{\sf z})_{\mathcal H}
\mbox{ for all } {\sf z}\in\mathcal V(\D_R)
\right\},
$$
and we set $A_R{\sf v}:={\sf f}$; . By the regularity theory for the stationary Stokes problem,
if ${\sf v}\in D(A_R)$, then $v\in W^{2,2}(\D_R)$ and there
exists a pressure $\pi\in W^{1,2}(\D_R)$, unique up to an
additive constant, such that
\begin{equation}\label{stokes}
A_R{\sf v}=
\left(
-\divv\TT(v,\pi),\
m^{-1}\int_\Sigma\TT(v,\pi)\cdot n\,dS,\
\I^{-1}\cdot\int_\Sigma x\times\TT(v,\pi)\cdot n\,dS
\right);
\end{equation}
see \cite[Lemma 3.2]{Ana+Galdi_2002}, where it is also shown that
the second-order derivatives of $v$ and the gradient
of $p$ satisfy the following estimate
\begin{equation}\label{stokes-est}
\|D^2v\|_{2,\D_R}+\|\nabla \pi\|_{2,\D_R}
\le C\left(
\|\divv\TT(v,p)\|_{2,\D_R}
+\|\DD(v)\|_{2,\D_R}
\right),
\end{equation}
with a constant $C$ independent of $R$.
In particular, in view of \eqref{stokes}, we also have
$$
\|D^2v\|_{2,\D_R}+\|\nabla \pi\|_{2,\D_R}
\le C\left(
\|A_R{\sf v}\|_{\mathcal H}
+\|\DD(v)\|_{2,\D_R}
\right).
$$
Here and below, the pressure is normalized by its mean
on a fixed $\D_{R_0}$. Finally, by the compact embedding
of $\mathcal V(\D_R)$ into $\mathcal H(\D_R)$, the operator
$A_R$ possesses a complete orthonormal system of
eigenvectors in $\mathcal H(\D_R)$.
\section{On the resolution of a linearized problem}
The main objective of this section is to establish the existence of strong solutions (in the sense of Prodi and Ladyzhenskaya) to a suitable linearized form of problem \eqref{the_model}. More precisely,
let $u$ be a vector field,   $\xi,\omega$ be scalar functions on $[0,T]$,  and  $\mathbb K:[0,T]\mapsto \mathbb R^{3\times 3}$ be a tensor field. We are interested in the resolution of the following initial-boundary value problem:
\begin{equation}\label{lin_model}
\left\{\begin{aligned}
\partial_t v&=\divv\TT(v,p)-(u-V)\cdot\nabla v-\omega\times v+f,\\
\divv v&=0,\\
v|_\Sigma&=\Psi+\Omega\times x,\qquad v\to0\text{ as }|x|\to\infty,\\
m\dot\Psi+m\omega\times\Psi&=-\int_\Sigma\TT(v,p)\cdot n\,dS+F,\\
\I\cdot\Omega+\mathbb K\cdot\Omega&=-\int_\Sigma x\times\TT(v,p)\cdot n\,dS+M,\\
 (v,\Psi,\Omega)(0)&=(v_0,\Psi_0,\Omega_0)=:{\sf v}_0,
\end{aligned}\right.
\end{equation}
where $V:=\xi(t)+\omega(t)\times x$. 
The precise formal linearization of  \eqref{the_model} is recovered by taking $f=0$ and 
$\mathbb K\cdot\Omega=\omega\times(\I\cdot\Omega)$. 
\par
Set 
\begin{equation}\label{ro}
\R_\omega v:=(\omega\times x)\cdot\nabla v-\omega\times v,\quad {\rm d}_\omega v:=\partial_t v-\R_\omega v.
\end{equation}
The following result holds.
\begin{Theorem}\label{regularity theorem}
Let $\D$ be of class $C^2$, and suppose
\begin{equation}\label{PS_linear}
u\in L^r(L^s(\D)),\qquad
{2\over r}+{3\over s}=1,\qquad
3<s\leq\infty,\qquad \xi,\omega\in L^2(0,T).
\end{equation}
Suppose, in addition, $\mathbb K\in L^2(0,T;\mathbb R^{3\times3})$,
$f\in L^2(L^2(\D))$ and $F,M\in L^2(0,T)$.
Then, for every ${\sf v}_0\in\mathcal H(\D)$,
there exists a solution to \eqref{lin_model} such that
\begin{equation}\label{reg}
\begin{gathered}
{\sf v}\in L^\infty(\mathcal H(\D))
          \cap L^2(\mathcal V(\D)),\\
t^{1/2}{\sf v}\in L^\infty(\mathcal V(\D)),\qquad
t^{1/2}v\in L^2(W^{2,2}(\D)),\\
t^{1/2}\dot\Psi,\ t^{1/2}\dot\Omega\in L^2(0,T),\\
t^{1/2}\nabla p,\ t^{1/2}{\rm d}_\omega v\in L^2(L^2(\D)),\\
t^{1/2}\partial_t v\in L^2(0,T;L^2(\D_L))
\quad\text{for every fixed }L,\\
v\in C((0,T];W^{1,2}(\D_L))
\quad\text{for every fixed }L.
\end{gathered}
\end{equation}
Moreover, ${\sf v}$ attains the initial data in the sense that
$$
\lim_{t\to0^+}\|{\sf v}(t)-{\sf v}_0\|_{\mathcal H}=0.
$$
If, in particular, ${\sf v}_0\in\mathcal V(\D)$, all the
above properties hold with the weight $t^{1/2}$ removed
and $C((0,T];W^{1,2}(\D_L))$ replaced by
$C([0,T];W^{1,2}(\D_L))$.
\end{Theorem}\begin{proof}
Following \cite{Ana+Galdi_2002}, we employ the ``invading domains'' approach. Precisely, let $\{\D_R\}_{R\in\mathbb N}$ be a sequence of domains such that $\D_{R_1}\subset \D_{R_2}$, $R_2>R_1$, and $\cup_R\D_R=\D$.  Then, in each domain $\D_R$ we consider the problem \eqref{lin_model}$_R$, obtained from \eqref{lin_model} by replacing $\D$ with $\D_R$ and adding  the supplementary boundary condition $v|_{\partial B_R}=0$. To solve problem \eqref{lin_model}$_R$, we shall use the Faedo--Galerkin method with the orthonormal basis $\{{\sf e}_j=(e_j,e_{j,1},e_{j,2})\}$ constituted by the eigenvectors of the operator $A_R$ with corresponding eigenvalues $\lambda_j$.  Thus, we set ${\sf v}_k=(v_k,\Psi_k,\Omega_k)$ where
$$
{v}_k=\sum_{j=1}^k c_j {e}_j\,, \ \ \Psi_k:=\sum_{j=1}^k c_j  e_{j,1}\,,\ \ \Omega_k:=\sum_{j=1}^k c_{j} { e}_{j,2}\,,
$$
and require that the coefficients $c_j=c_j(t)$ solve the following system of differential equations
\begin{align}\label{gal}
(\dot{\sf v}_k,{\sf e}_j)_{\mathcal H}+a_R({\sf v}_k,{\sf e}_j)
&=((\R_\omega v_k-(u-\xi)\cdot\nabla v_k+f),e_{j})\notag\\
&\quad +(F-m\omega\times\Psi_k)\cdot e_{j,1}+(M-{\mathbb K}\cdot\Omega_k)\cdot e_{j,2}\,,\quad j=1,\ldots,k.
\end{align}
To \eqref{gal} we append the initial conditions 
\begin{equation}\label{ic}
c_j(0)=({\sf v}_{0R},{\sf e}_j)_{\cal H}\,,\quad j=1,\ldots,k.
\end{equation}
where $\{{\sf v}_{0R}\}\subset {\cal V}(\D)$,  ${\sf v}_{0R}(x)=0$ for$ |x|\geq R$ and, moreover,
 ${\sf v}_{0R}\longrightarrow {\sf v}_0\ \text{in } {\cal V}\,.$
 Thanks to the properties of the basis $\{{\sf e}_j\}$ and
the convergence of ${\sf v}_{0R}$ to ${\sf v}_0$ in
$\mathcal V$, we have
\begin{equation}\label{data}
\|{\sf v}_k(0)\|_{\mathcal V}
\le \|{\sf v}_{0R}\|_{\mathcal V}
\le C\|{\sf v}_0\|_{\mathcal V},
\end{equation}
with $C$ independent of $k$ and $R$.
The initial-value problem \eqref{gal}\eqref{ic} is linear, has integrable coefficients and thus a unique absolutely continuous solution in $[0,T]$, arbitrary $T>0$. We shall now show a number of uniform estimates on this solution. 

\medskip\noindent\noindent{\it Energy estimate.}
Testing \eqref{gal} with ${\sf v}_k$ and integrating
by parts the term involving $V$, we deduce
$$
\begin{aligned}
{1\over 2}{d\over dt}\|{\sf v}_k\|_{\mathcal H}^2
+a_R({\sf v}_k,{\sf v}_k)
={}&-(u\cdot\nabla v_k,v_k)
+{1\over 2}\int_\Sigma V\cdot n\,|{\sf v}_k|^2\,dS\\
&+(f,v_k)+F\cdot\Psi_k
+(M-\mathbb K\cdot\Omega_k)\cdot\Omega_k.
\end{aligned}
$$
Since ${\sf v}_k|_\Sigma=\Psi_k+\Omega_k\times x$, we have
$$
\left|\int_\Sigma V\cdot n\,|{\sf v}_k|^2\,dS\right|
\leq C(|\xi|+|\omega|)\|{\sf v}_k\|_{\mathcal H}^2,
$$
with $C$ independent of $k$ and $R$. Moreover, by
H\"older's and the Gagliardo--Nirenberg inequalities,
followed by Young's inequality, we get, for any
$\varepsilon>0$ (see e.g. \cite[Lemma 4.1]{Intro to NS_Galdi}),
$$
|(u\cdot\nabla v_k,v_k)|
\leq \|u\|_s\|\nabla v_k\|_2
\|v_k\|_{\frac{2s}{s-2}}\leq C\|u\|_s
a_R({\sf v}_k,{\sf v}_k)^{\frac{1}{2}(1+\frac{3}{s})}
\|v_k\|_{\mathcal H}^{1-\frac{3}{s}}\leq \varepsilon a_R({\sf v}_k,{\sf v}_k)
+C_\varepsilon\|u\|_s^r\|v_k\|_{\mathcal H}^2,
$$
with $r,s$ as in \eqref{PS}. The constant $C$, and thus $C_\varepsilon$,  is independent of $R$,
as is readily seen by extending $v_k$ by its rigid
velocity in $\B$ and by zero outside $B_R$.
Consequently, choosing $\varepsilon$ sufficiently small,
we obtain
$$
\begin{aligned}
{d\over dt}\|{\sf v}_k\|_{\mathcal H}^2
+a_R({\sf v}_k,{\sf v}_k)
\leq{}& C(1+\|u\|_s^r+|\xi|+|\omega|+|\mathbb K|)
\|{\sf v}_k\|_{\mathcal H}^2\\
&+C(\|f\|_2^2+|F|^2+|M|^2).
\end{aligned}
$$
Therefore, by \eqref{PS}, Gronwall's lemma and the estimate
of the initial data, we conclude that
\begin{equation}\label{energy}
\sup_{t\in[0,T]}\|{\sf v}_k(t)\|_{\mathcal H}^2
+\int_0^T a_R({\sf v}_k,{\sf v}_k)\,dt\leq D,
\end{equation}
with $D$ independent of $k$ and $R$.
\par
\medskip\noindent\emph{Estimate of the rotational term.}
To obtain higher energy estimate independent of $R$, we need to control the rotational term $\mathscr R_\omega$. To this end, let $\rho_1, \rho_2$ be {\em fixed} positive numbers with $\bar{\cal B}\Subset B_{\rho_1}\Subset B_{\rho_2}\Subset \D_R$, for all $R\in\mathbb N.$ Choose a smooth function $\chi=\chi(|x|)$ such that
$
\chi(|x|)=0$ for $|x|\le \rho_1$ and $
\chi(|x|)=1$ for $|x|\ge \rho_2\,.$
and  put
\begin{equation}\label{elb}
b:=\chi(x)(\omega\times x),\qquad L_b v:=b\cdot\nabla v-v\cdot\nabla b,\quad {\sf v}\in D(A_R).
\end{equation}
Observing that
 \begin{equation}\label{Lb}
L_bv
=\chi(\omega\times x)\cdot\nabla v
-\chi\,\omega\times v
 -(v\cdot\nabla\chi)(\omega\times x)=\chi\,\mathscr R_\omega v
-(v\cdot\nabla\chi)(\omega\times x),
\end{equation}
we infer
$$
{
\mathscr R_\omega v-L_bv
=(1-\chi)\mathscr R_\omega v
+(v\cdot\nabla\chi)(\omega\times x).
}
$$
Thus, taking into account that both terms have their support contained in $\overline{\D_{\rho_2}}$, it follows that 
\begin{equation}\label{er}
\|\R_\omega v-L_bv\|_2\le C|\omega|\|v\|_{1,2},
\end{equation}
for some $C>0$ depending only on $\D$.
Obviously,
\begin{equation}\label{b0}
\|\nabla b\|_\infty+\|D^2b\|_\infty\le C|\omega|,
\end{equation}
and $L_bv\in W^{1,2}(\D_R)$.
Since $\chi$ is radial,  
\begin{equation}
\divv b=\nabla\chi\cdot \omega\times x=0, 
\label{div}
\end{equation}
and \begin{equation}
b\cdot n|_{{\partial B}_R}=\chi\omega\times x\cdot x/|x|=0.
\label{b} 
\end{equation}
Using $\divv{ v}=0$ and  \eqref{div}, we have
$$
\operatorname{div}L_bv=\partial_i(b_l\partial_lv_i)-\partial_i(v_l\partial_l b_i)=\partial_ib_l\partial_lv_i-\partial_iv_l\partial_l b_i=0\,,
$$
and, by the properties of $\chi$,  $L_b|_\Sigma=0$. Furthermore, from \eqref{b} and the fact that $v|_{\partial B_R}=0$, we  also have $L_bv|_{\partial B_R}=0$. We may then conclude that
 $\ell:=(L_bv,0,0)\in\mathcal V(\D_R)$.  
By the definition of $A_R$, we have
$$
({\sf \ell},A_R{\sf v})_{\mathcal H}
=2\nu(\DD(v),\DD(L_bv)).
$$
Moreover, by a direct calculation,
$$
|\DD(L_bv)-b\cdot\nabla\DD(v)|
\le C\big(|\nabla b||\nabla v|+|D^2b||v|\big).
$$
Observing that, by \eqref{div}, \eqref{b} and the fact that
$b=0$ on $\Sigma$,
$$
(\DD(v),b\cdot\nabla\DD(v))
=\frac12\int_{\D_R}b\cdot\nabla|\DD(v)|^2\,dx=0,
$$
from \eqref{b0} and \eqref{korn} we infer
\begin{equation}
|({\sf \ell},A_R{\sf v})_{\mathcal H}|
=|(L_bv,\divv\TT(v,p))|
\le C|\omega|\|{\sf v}\|_{\mathcal V}^2.
\label{elle}
\end{equation}
Hence, employing \eqref{er} and \eqref{elle}, fot every $\varepsilon>0$,
\begin{equation}\label{rot-est}\begin{aligned}
|(\mathscr R_\omega v,\divv \mathbb T(v,p))|\le &|(\mathscr R_\omega v-L_bv,\divv \mathbb T(v,p))|+|(L_bv,\divv \mathbb T(v,p))|\\[1mm] 
\le& 
\varepsilon\|A_R{\sf v}\|_{\mathcal H}^2+C_\varepsilon(|\omega|+|\omega|^2)\|{\sf v}\|_{\mathcal V}^2,
\end{aligned}
\end{equation}
with $C_\varepsilon$ independent of $R$.
\par
\medskip\noindent\emph{Higher estimate.}
Multiply \eqref{gal} by $\lambda_j c_j$ and sum. We get
$$\begin{aligned}
\tfrac12\frac d{dt}a_R({\sf v}_k,{\sf v}_k)+\|A_R{\sf v}_k\|_{\mathcal H}^2=&-((\mathscr R_\omega v_k-(u-\xi)\cdot\nabla v_k+f,\divv\mathbb T(v_k,p_k))\\&+(F-m\omega\times\Psi_k)\cdot{\sf T_1}+(M-\mathbb K\cdot\Omega_k)\cdot{\sf T}_2,
\end{aligned}
$$
where
$$
{\sf T_1}=m^{-1}\int_\Sigma\mathbb T(v_k,p_k)\cdot n\,dS\,,\ \ {\sf T_2}=\I^{-1}\int_\Sigma x\times \mathbb T(v_k,p_k)\cdot n\,dS\,.
$$
By H\"older's and the Gagliardo--Nirenberg inequalities,
with $\theta=3/s<1$, and by \eqref{korn} and \eqref{stokes-est}, we have (subscript $``k$'' omitted)
\begin{equation}\label{nonl}
\begin{aligned}
\|u\cdot\nabla v\|_2
\le \|u\|_s\|\nabla v\|_{\frac{2s}{s-2}}&\le C\|u\|_s\|\nabla v\|_2^{1-\theta}
\big(\|D^2v\|_2+\|\nabla v\|_2\big)^\theta\\
&\le C\|u\|_s\|{\sf v}\|_{\mathcal V}^{1-\theta}
\big(\|A_R{\sf v}\|_{\mathcal H}
+\|{\sf v}\|_{\mathcal V}\big)^\theta.
\end{aligned}
\end{equation}
The constant $C$ is independent of $R$, by extending the functions across the fixed inner boundary, then proving the inequality on the ball of radius 1 and finally rescaling back to the ball of radius $R$.
Young's inequality, with $r=2/(1-\theta)$, gives
$$|(u\cdot\nabla v,\divv\TT(v,p))|\le\varepsilon\|A_R{\sf v}\|_{\mathcal H}^2+C_\varepsilon(1+\|u\|_s^r)\|{\sf v}\|_{\mathcal V}^2.$$
The convective term $\xi\cdot\nabla v$ is bounded by $\varepsilon\|A_R{\sf v}\|_{\mathcal H}^2+C_\varepsilon|\xi|^2\|{\sf v}\|_{\mathcal V}^2$. Moreover, by Cauchy's and Young's inequalities,
$$\begin{aligned}
|(f,\divv\mathbb T(v,p))+&(F-m\omega\times\Psi)\cdot{\sf T_1}+(M-\mathbb K\cdot\Omega)\cdot{\sf T}_2|
\\[1mm]
&\le \varepsilon \|A_R{\sf v}\|_{\cal H}^2+C_\varepsilon\bigl[(|\omega|^2+|\mathbb K|^2)\|{\sf v}\|_{\cal V}^2+\|f\|_2^2+|F|^2+|M|^2)\,.
\end{aligned}
$$
If we combine these estimates with \eqref{rot-est} and choose $\varepsilon$ small,  we infer (restoring the subscript ``$k$'')
\begin{align*}
\frac d{dt}a_R({\sf v}_k,{\sf v}_k)+\|A_R{\sf v}_k\|_{\mathcal H}^2
&\le C g(t)\|{\sf v}_k\|_{\mathcal V}^2+C h(t),\\
g(t)&=1+\|u\|_s^r+|\xi|^2+|\omega|^2+|K|^2,\\
h(t)&=\|f\|_2^2+|F|^2+|M|^2\,,
\end{align*}
where $C>0$ depends only on $\D$ and the physical parameters.
Since, by assumption, $g,h\in L^1(0,T)$,  after multiplying both sides of this inequality by $t>0$ and using  Gronwall's lemma, with the help of \eqref{data} and \eqref{energy} we conclude
\begin{equation}\label{uniform}
\sup_{t\in 0,T]}\left(t\,\|{\sf v}_k(t)\|_{\mathcal V}^2\right)+\int_0^T(t\, \|A_R{\sf v}_k\|_{\mathcal H}^2)\,dt\le C.
\end{equation}
In particular, by \eqref{stokes-est}, \eqref{uniform} provides a uniform bound on the second spatial derivatives and the pressure gradient in $L^2(L^2(\D_R))$.
\par
\medskip
\noindent
{\it Estimate of the time derivative.}
Multiplying \eqref{gal} by $\dot c_j$ and summing over $j$, we obtain
$$
\begin{aligned}
\|\dot{\sf v}_k\|_{\mathcal H}^2
+\frac12\frac{d}{dt}a_R({\sf v}_k,{\sf v}_k)
={}&(\mathscr R_\omega v_k-(u-\xi)\cdot\nabla v_k+f,\partial_t v_k)\\
&+(F-m\omega\times\Psi_k)\cdot\dot\Psi_k+(M-\mathbb K\cdot\Omega_k)\cdot\dot\Omega_k.
\end{aligned}
$$
Observing that
$$
\|\mathscr R_\omega v_k\|_2\le C_R|\omega|\|{\sf v}_k\|_{\mathcal V},
$$
by Cauchy's and Young's inequalities and the previous estimate of the
convective term, we infer
$$
\|\dot{\sf v}_k\|_{\mathcal H}^2
+\frac{d}{dt}a_R({\sf v}_k,{\sf v}_k)
\le C_R g(t)\|{\sf v}_k\|_{\mathcal V}^2
+C\|A_R{\sf v}_k\|_{\mathcal H}^2+Ch(t).
$$
Integrating over $(0,T)$ and using \eqref{data} and \eqref{uniform}, we obtain
$$
\int_0^T\|\dot{\sf v}_k\|_{\mathcal H}^2\,dt\le C_R,
$$
where $C_R$ is independent of $k$.

\medskip
\noindent
{\it Passage to the limit as $k\to\infty$.}
For each fixed $R$ and every $\tau\in(0,T)$, the preceding
estimates provide bounds on ${\sf v}_k$ in
$L^\infty(\tau,T;\mathcal V(\D_R))\cap L^2(\tau,T;D(A_R))$
and on $\dot{\sf v}_k$ in $L^2(\tau,T;\mathcal H(\D_R))$,
independent of $k$. Thus, by the compact embedding of
$D(A_R)$ into $\mathcal V(\D_R)$, a diagonal procedure
allows us to select a subsequence, again denoted by
$\{{\sf v}_k\}$, such that
\begin{equation}
\begin{aligned}
{\sf v}_k&\rightharpoonup^*{\sf v}_R
&&\mbox{in }L^\infty(0,T;\mathcal H(\D_R)),\\
{\sf v}_k&\rightharpoonup{\sf v}_R
&&\mbox{in }L^2(0,T;\mathcal V(\D_R)),\\
t^{1/2}{\sf v}_k&\rightharpoonup^*t^{1/2}{\sf v}_R
&&\mbox{in }L^\infty(0,T;\mathcal V(\D_R)),\\
t^{1/2}{\sf v}_k&\rightharpoonup t^{1/2}{\sf v}_R
&&\mbox{in }L^2(0,T;D(A_R)),\\
t^{1/2}\dot{\sf v}_k&\rightharpoonup
t^{1/2}\dot{\sf v}_R
&&\mbox{in }L^2(0,T;\mathcal H(\D_R)),\\
{\sf v}_k&\longrightarrow{\sf v}_R
&&\mbox{in }L^2(\tau,T;\mathcal V(\D_R)),
\end{aligned}
\label{conv}
\end{equation}
for every $\tau\in(0,T)$.
Passing to the limit in the integrated form of \eqref{gal},
using \eqref{conv} and the completeness of the system
$\{{\sf e}_j\}$ in $\mathcal H(\D_R)$, we obtain
$$
\dot{\sf v}_R+A_R{\sf v}_R=P_R{\sf g}_R
\qquad\mbox{a.e. in }(0,T),
$$
where
$$
{\sf g}_R:=\left(
\begin{array}{c}
\mathscr R_\omega v_R-(u-\xi)\cdot\nabla v_R+f\\[2pt]
m^{-1}F-\omega\times\Psi_R\\[2pt]
\I^{-1}\cdot(M-\mathbb K\cdot\Omega_R)
\end{array}\right).
$$
Moreover, since ${\sf v}_k(0)\to{\sf v}_{0R}$ in
$\mathcal H(\D_R)$, passage to the limit in the integrated
form of \eqref{gal} over $(0,T)$ yields
$$
{\sf v}_R(0)={\sf v}_{0R}
$$
in the weak sense of $\mathcal H(\D_R)$. In fact,
for each $j\in\mathbb N$, all terms occurring in the
equation for $({\sf v}_R,{\sf e}_j)_{\mathcal H}$ are
integrable over $(0,T)$. Thus,
$({\sf v}_R,{\sf e}_j)_{\mathcal H}$ is absolutely
continuous in $[0,T]$, and its value at $t=0$ is
$({\sf v}_{0R},{\sf e}_j)_{\mathcal H}$. By the
completeness of $\{{\sf e}_j\}$ and the boundedness of
${\sf v}_R$ in $L^\infty(0,T;\mathcal H(\D_R))$, we have
$$
{\sf v}_R\in C_w([0,T];\mathcal H(\D_R)).
$$
By the generalized Helmholtz decomposition \eqref{hel},
there exists a function $q_R$, normalized by its mean
on a fixed inner domain, with
$$
t^{1/2}q_R\in L^2(0,T;W^{1,2}(\D_R)),
$$
such that
$$
(\operatorname{Id}-P_R){\sf g}_R=
\left(\nabla q_R,-m^{-1}\int_\Sigma q_R n\,dS,
-\I^{-1}\cdot\int_\Sigma q_R\,x\times n\,dS\right).
$$
Thus, employing \eqref{stokes}, with $\pi_R$ denoting
the pressure associated with $A_R{\sf v}_R$, we conclude
that $(v_R,p_R,\Psi_R,\Omega_R)$, where
$p_R:=\pi_R+q_R$, satisfies the full system
\eqref{lin_model}$_R$ almost everywhere.
Moreover, by \eqref{uniform} and weak lower
semicontinuity, we have
$$
\mathop{\rm ess\,sup}_{t\in(0,T)}
t\|{\sf v}_R(t)\|_{\mathcal V}^2
+\int_0^T t\|A_R{\sf v}_R\|_{\mathcal H}^2\,dt\le C,
$$
where $C$ is independent of $R$. By \eqref{stokes-est},
this implies, in particular,
\begin{equation}\label{pi}
\int_0^T t\left(
\|D^2v_R\|_2^2+\|\nabla\pi_R\|_2^2
\right)\,dt\le C.
\end{equation}
\medskip
\noindent
{\it Uniform estimates of the pressure gradient and rigid
accelerations.}
We write
$$
{\sf g}_R=\ell_R+{\sf h}_R,\qquad
\ell_R:=(L_bv_R,0,0),
$$
where
$$
{\sf h}_R:=\left(\begin{array}{c}
\mathscr R_\omega v_R-L_bv_R-(u-\xi)\cdot\nabla v_R+f\\[2pt]
m^{-1}F-\omega\times\Psi_R\\[2pt]
\I^{-1}\cdot(M-\mathbb K\cdot\Omega_R)
\end{array}\right),
$$
and $L_b$ is given in \eqref{elb}.
By \eqref{Lb}, \eqref{nonl} and Young's inequality, we have
$$
\|{\sf h}_R\|_{\mathcal L}^2
\le C\left(
\|A_R{\sf v}_R\|_{\mathcal H}^2
+g(t)\|{\sf v}_R\|_{\mathcal V}^2+h(t)
\right),
$$
where $g$ and $h$ are the integrable functions introduced
above and $C$ is independent of $R$. Multiplying both
sides of this inequality by $t$ and integrating over
$(0,T)$, from \eqref{uniform} we deduce
\begin{equation}\label{h}
\int_0^T t\|{\sf h}_R\|_{\mathcal L}^2\,dt\le C,
\end{equation}
with $C$ independent of $R$.
By the properties of $L_bv_R$, it follows that
$\ell_R\in\mathcal H(\D_R)$. Thus $P_R\ell_R=\ell_R$,
and we deduce
$$
(\operatorname{Id}-P_R){\sf g}_R=
(\operatorname{Id}-P_R){\sf h}_R.
$$
Consequently, by the orthogonality of $P_R$,
$$
\|\nabla q_R\|_2\le
\|(\operatorname{Id}-P_R){\sf h}_R\|_{\mathcal L}
\le\|{\sf h}_R\|_{\mathcal L}.
$$
Recalling that $p_R=\pi_R+q_R$, from \eqref{pi}
and \eqref{h} we thus obtain
$$
\int_0^T t\|\nabla p_R\|_2^2\,dt\le C,
$$
with $C$ independent of $R$. Furthermore, from
$$
\dot{\sf v}_R+A_R{\sf v}_R=\ell_R+P_R{\sf h}_R,
$$
and observing that the rigid components of $\ell_R$
are zero, we infer
$$
|\dot\Psi_R|+|\dot\Omega_R|
\le C\left(\|A_R{\sf v}_R\|_{\mathcal H}
+\|{\sf h}_R\|_{\mathcal L}\right),
$$
so that
$$
\int_0^T t\left(
|\dot\Psi_R|^2+|\dot\Omega_R|^2
\right)\,dt\le C,
$$
with $C$ independent of $R$. Finally, from the fluid
equation
$$
{\rm d}_\omega v_R=\nu\Delta v_R-\nabla p_R
-(u-\xi)\cdot\nabla v_R+f,
$$
employing again \eqref{nonl} and \eqref{uniform},
we also deduce
$$
\int_0^T t\|{\rm d}_\omega v_R\|_2^2\,dt\le C,
$$
with $C$ independent of $R$.
\par
\medskip
\noindent
{\it Passage to the limit as $R\to\infty$.}
Recalling the definition of ${\rm d}_\omega$, we have,
for each fixed $L$ and $R>L$,
$$
\|\partial_t v_R\|_{2,\D_L}
\le \|{\rm d}_\omega v_R\|_{2,\D_L}
+C_L|\omega|\|{\sf v}_R\|_{\mathcal V}.
$$
Consequently, from the uniform estimates just established
and \eqref{uniform}, we deduce
$$
\int_0^T t\|\partial_t v_R\|_{2,\D_L}^2\,dt\le C_L,
$$
with $C_L$ independent of $R$.

In particular, for each fixed $L$ and every
$\tau\in(0,T)$, $v_R$ is uniformly bounded in
$$
L^\infty(\tau,T;W^{1,2}(\D_L))
\cap L^2(\tau,T;W^{2,2}(\D_L))
\cap W^{1,2}(\tau,T;L^2(\D_L)).
$$
Thus, by a diagonal procedure and arguments analogous to
those employed in \cite{Ana+Galdi_2002}, we may pass to
the limit as $R\to\infty$ and obtain a solution to
\eqref{lin_model} enjoying all the regularity properties
listed in \eqref{reg}. In particular, the last property
follows from the continuous embedding
$$
W^{1,2}(\tau,T;L^2(\D_L))
\cap L^2(\tau,T;W^{2,2}(\D_L))
\hookrightarrow C([\tau,T];W^{1,2}(\D_L)),
$$
and the arbitrariness of $\tau\in(0,T)$.
It remains to show that ${\sf v}$ attains the initial
data ${\sf v}_0$ in the norm of $\mathcal H(\D)$.
To this end, we first observe that, by the original
unweighted energy estimate, the sequence $\{{\sf v}_R\}$,
extended by zero outside $\D_R$, is bounded in
$$
L^\infty(0,T;\mathcal H(\D))
\cap L^2(0,T;\mathcal V(\D)).
$$
This, along with the assumptions on the prescribed
coefficients, allows us to pass to the limit in the
weak formulation of the equations over the whole
interval $(0,T)$, with test functions of bounded
spatial support. Since ${\sf v}_{0R}\to{\sf v}_0$ in
$\mathcal H(\D)$, we thus obtain
$$
{\sf v}\in C_w([0,T];\mathcal H(\D)),
\qquad {\sf v}(0)={\sf v}_0.
$$
On the other hand, integrating the differential
inequality leading to the energy estimate and applying
Gronwall's lemma, we obtain
$$
\|{\sf v}_k(t)\|_{\mathcal H}^2
\le
\left(\|{\sf v}_k(0)\|_{\mathcal H}^2
+C\int_0^t h(s)\,ds\right)
\exp\left(C\int_0^t g(s)\,ds\right),
$$
with $C$ independent of $k$ and $R$.
By passing first to the limit as $k\to\infty$
and then as $R\to\infty$, we deduce
$$
\|{\sf v}(t)\|_{\mathcal H}^2
\le
\left(\|{\sf v}_0\|_{\mathcal H}^2
+C\int_0^t h(s)\,ds\right)
\exp\left(C\int_0^t g(s)\,ds\right).
$$
The latter inequality holds for almost every $t\in(0,T)$
and, by the weak continuity of ${\sf v}$, for every
$t\in[0,T]$. Since $g,h\in L^1(0,T)$, it follows that
$$
\limsup_{t\to0^+}
\|{\sf v}(t)\|_{\mathcal H}^2
\le \|{\sf v}_0\|_{\mathcal H}^2.
$$
Combining this inequality with
${\sf v}(t)\rightharpoonup{\sf v}_0$ in $\mathcal H(\D)$
as $t\to0^+$, we conclude that
$$
\lim_{t\to0^+}\|{\sf v}(t)-{\sf v}_0\|_{\mathcal H}=0.
$$
Finally, if ${\sf v}_0\in\mathcal V(\D)$, we may choose
${\sf v}_{0R}\to{\sf v}_0$ in $\mathcal V(\D)$ and
integrate the higher-order differential inequality
without multiplying it by $t$. In this case all the
preceding arguments apply with the time weight removed,
thus completing the proof.\end{proof}
\section{A density result}
In order to show our main theorem,  we need to establish a density result of smooth functions in suitable spaces. To show the latter, in turn, we first prove a rotation-equivariant property of solutions to the right inverse of the divergence operator. 
Precisely, we have the following.  
\begin{Lemma}\label{bog}
Set ${\cal S}_R:=B_{2R}\setminus\overline{B_R}$, and let $1<q<\infty$.  For every $f\in L^q({\cal S}_R)$
with zero mean, there exists
$z=z[f]\in W^{1,q}_0({\cal S}_R)$ satisfying
\begin{equation}\label{div-problem}
\divv z=f\quad\mbox{in } {\cal S}_R,\qquad
z=0\quad\mbox{on } \partial {\cal S}_R,
\end{equation}
and
\begin{equation}\label{div-estimate}
R^{-1}\|z\|_{q}+\|\nabla z\|_{q}
\leq C\|f\|_{q},
\end{equation}
with $C=C(q)$ independent of $R$. Moreover, the correspondence $f\mapsto z[f]$ is
linear and, if $f\in W_0^{1,q}(S_R)$, then
$z\in W_0^{2,q}(S_R)$ and
$$
\|D^2z\|_q\leq C\left(R^{-1}\|f\|_q+\|\nabla f\|_q\right).
$$\begin{equation}\label{es1}
\|D^2z\|_q\leq C\left(R^{-1}\|f\|_q+\|\nabla f\|_q\right).
\end{equation}
Finally, if $f\in W^{1,q}({\cal S}_R)$, for every
$\omega\in\mathbb R^3$ we have
\begin{equation}\label{comm}
\R_\omega z[f]=z[(\omega\times x)\cdot\nabla f],
\end{equation}
with
$
\R_\omega z$ given in \eqref{ro}.
\end{Lemma}

\begin{proof}
Let $z^{(0)}=z^{(0)}[f]$ be a solution to
\eqref{div-problem}, depending linearly on $f$ and
satisfying \eqref{div-estimate}, \eqref{es1}.
The existence of such a solution is classical
(see \cite[Section III.3]{Steady State Problems_Galdi}),
with the independence of the constants of $R$ obtained
by scaling from the unit annulus.
Let $Q=Q(\alpha,\beta,\gamma)$ be a rotation matrix,
where $\alpha,\beta,\gamma$ are the Euler angles, with
$0\leq\alpha,\gamma\leq 2\pi$ and $0\leq\beta\leq\pi$.
Since ${\cal S}_R$ is invariant under rotations, one readily
checks that the function
$$
z_Q(x):=Q^\top z^{(0)}[f(Q^\top\cdot)](Qx)
$$
is also a solution to \eqref{div-problem}, satisfying
the same estimates uniformly in $Q$. Consequently,
so is the function
$$
\begin{aligned}
z[f](x):={1\over 8\pi^2}
\int_0^{2\pi}\int_0^\pi\int_0^{2\pi}
z_Q(x)\sin\beta\,d\gamma\,d\beta\,d\alpha.
\end{aligned}
$$
Clearly, $z[f]$ depends linearly on $f$.
For brevity, we shall write the above integral as
$$
z[f](x)=\int_{SO(3)}
Q^\top z^{(0)}[f(Q^\top\cdot)](Qx)\,dQ,
$$
where
$$
dQ={1\over 8\pi^2}\sin\beta\,
d\alpha\,d\beta\,d\gamma.
$$
Recall that this integral is invariant under the
change of variable $Q\mapsto QP$, for any given
rotation matrix $P$. Thus, replacing $f$ by
$f(P^\top\cdot)$ and setting $Q'=QP$, we get
$$
\begin{aligned}
z[f(P^\top\cdot)](x)
&=\int_{SO(3)}
Q^\top z^{(0)}[f(P^\top Q^\top\cdot)](Qx)\,dQ\\
&=P\int_{SO(3)}
Q'^\top z^{(0)}[f(Q'^\top\cdot)]
(Q'P^\top x)\,dQ'\\
&=Pz[f](P^\top x).
\end{aligned}
$$
Now, let $f\in W^{1,q}({\cal S}_R)$ and choose
$P=P(\theta)=\exp(\theta A)$, where
$Ax=\omega\times x$. Since
$$
P(0)=I,\qquad
P'(0)=A,\qquad
(P^\top)'(0)=-A,
$$
differentiating both sides of the above identity
with respect to $\theta$ at $\theta=0$, we find
$$
z[(\omega\times x)\cdot\nabla f]
=(\omega\times x)\cdot\nabla z[f]
-\omega\times z[f],
$$
which proves \eqref{comm}. The differentiation
is justified by the linearity and continuity of
the map $f\mapsto z[f]$ and the fact that, for
$g\in W^{1,q}({\cal S}_R)$,
$$
{g(P^\top(\theta)x)-g(x)\over\theta}
\to -(\omega\times x)\cdot\nabla g(x)
\quad\mbox{in } L^q({\cal S}_R),
$$
as $\theta\to0$. Notice, finally, that
$(\omega\times x)\cdot\nabla f$ has zero mean over
${\cal S}_R$, since $\omega\times x$ is solenoidal and
tangent to $\partial {\cal S}_R$.
\end{proof}
\par
Let $\mathscr T_\omega(\mathcal D_T)$ denote the class
of triples ${\sf\Phi}=(\Phi,\Phi_1,\Phi_2)$ satisfying
the following properties:
\begin{equation}\label{clast}
\begin{gathered}
\Phi\in L^\infty(W^{1,2}(\D))\cap L^2(W^{2,2}(\D)),\qquad
d_\omega\Phi\in L^2(L^2(\D)),\\
\Phi_1,\Phi_2\in W^{1,2}(0,T),\\
\divv\Phi=0,\qquad
\Phi|_\Sigma=\Phi_1+\Phi_2\times x,\\
{\sf\Phi}(T)=0.
\end{gathered}
\end{equation}
The following density property holds.
\begin{Lemma}\label{density}
Suppose $\omega\in L^2(0,T)$ and let
${\sf\Phi}=(\Phi,\Phi_1,\Phi_2)\in
\mathscr T_\omega(\mathcal D_T)$.
Then there exists a sequence
${\sf\Phi}_n=(\Phi_n,\Phi_{n,1},\Phi_{n,2})\in
\mathscr T_\omega(\mathcal D_T)$,
smooth in time, with bounded spatial support and
vanishing in a neighborhood of $T$, such that
$$
\begin{aligned}
\Phi_n&\to\Phi
&&\mbox{in } L^2(W^{2,2}(\D)),\\
{\rm d}_\omega\Phi_n&\to{\rm d}_\omega\Phi
&&\mbox{in } L^2(L^2(\D)),\\
\Phi_{n,i}&\to\Phi_i
&&\mbox{in } W^{1,2}(0,T),\quad i=1,2.
\end{aligned}
$$
Moreover,
$$
\sup_n\|\Phi_n\|_{L^\infty(W^{1,2}(\D))}<\infty.
$$
\end{Lemma}
\begin{proof}
Let $\zeta_R(x)=\zeta(|x|/R)$ be a smooth radial
cut-off equal to one on $B_R$ and zero outside
$B_{2R}$, with its derivatives supported strictly
inside the annulus. Take $R$ large enough to
contain the body and set
$$
g_R=\nabla\zeta_R\cdot\Phi,\qquad
z_R=z[g_R],\qquad
\Phi_R=\zeta_R\Phi-z_R,
$$
where $z_R$ is extended by zero. The mean of $g_R$
is zero since $\Phi$ is solenoidal and its rigid
trace has zero total flux. Thus $\Phi_R$ is
solenoidal, has the same rigid trace as $\Phi$,
and is supported in $\overline B_{2R}$.
We then set
$$
{\sf\Phi}_R=(\Phi_R,\Phi_1,\Phi_2).
$$
By Lemma \ref{bog},
\begin{align*}
\|z_R\|_2&\le C\|\Phi\|_{2,{\cal S}_R},\\
\|\nabla z_R\|_2
&\le CR^{-1}\|\Phi\|_{2,{\cal S}_R},\\
\|D^2z_R\|_2
&\le C(R^{-2}\|\Phi\|_{2,{\cal S}_R}
+R^{-1}\|\nabla\Phi\|_{2,{\cal S}_R}).
\end{align*}
Consequently,
$$
\Phi_R\to\Phi\quad\mbox{in } L^2(W^{2,2}),
\qquad
\|\Phi_R\|_{L^\infty(W^{1,2})}
\le C\|\Phi\|_{L^\infty(W^{1,2})},
$$
with $C$ independent of $R$.
Since $\zeta_R$ is radial,
${\rm d}_\omega(\zeta_R\Phi)=
\zeta_R{\rm d}_\omega\Phi$. Also, writing
$Ax=\omega\times x$, we have
$$
(Ax)\cdot\nabla(\nabla\zeta_R)=A\nabla\zeta_R.
$$
By skew symmetry,
$$
(\omega\times x)\cdot\nabla g_R
=\nabla\zeta_R\cdot\R_\omega\Phi.
$$
On the fixed annulus the ordinary time derivative
of $\Phi$ belongs to $L^2(L^2)$, by the assumptions
on ${\rm d}_\omega\Phi$ and $\omega$.
Therefore, by the linearity and continuity of the
correspondence $f\mapsto z[f]$, we have
$\partial_t z_R=z[\partial_t g_R]$.
Using \eqref{comm}, we obtain
\begin{equation}\label{key}
{\rm d}_\omega z_R
=z[\nabla\zeta_R\cdot{\rm d}_\omega\Phi].
\end{equation}
Notice that the argument of $z$ on the right-hand
side of \eqref{key} has zero mean, being the
difference of the time derivative of $g_R$ and
its rotational derivative, both of which have
zero mean. By Lemma \ref{bog}, it follows that
$$
\|{\rm d}_\omega z_R\|_2
\le C\|{\rm d}_\omega\Phi\|_{2,{\cal S}_R},
$$
and hence
\begin{equation}\label{graphconv}
\|{\rm d}_\omega(\Phi_R-\Phi)\|_{L^2(L^2)}
\le C\|{\rm d}_\omega\Phi\|_
{L^2(L^2(\D\setminus B_R))}\to0,
\end{equation}
as $R\to\infty$.
Next, fix $R$. Since $\Phi_R$ has bounded spatial
support, we have
$$
\|\R_\omega\Phi_R\|_{L^2(L^2)}
\le C_R\|\omega\|_{L^2(0,T)}
\|\Phi_R\|_{L^\infty(W^{1,2})},
$$
so that $\partial_t\Phi_R\in L^2(L^2)$.
By interpolation,
$\Phi_R\in C([0,T];W^{1,2})$ and, by construction,
${\sf\Phi}_R(T)=0$.
Let $\eta_h$ be a smooth time cut-off equal to one
for $0\le t\le T-2h$ and zero for $t\ge T-h$,
with $0\le\eta_h\le1$ and $|\eta_h'|\le C/h$.
Since $\Phi_R(T)=0$, we have
$$
\eta_h\Phi_R\to\Phi_R
\quad\mbox{in } C([0,T];W^{1,2})\cap L^2(W^{2,2}).
$$
Moreover, by Schwarz's inequality,
$$
\int_0^T\|\eta_h'\Phi_R\|_2^2\,dt
\le C\int_{T-2h}^T\|\partial_t\Phi_R\|_2^2\,dt
\to0,
$$
as $h\to0$, which implies
$$
\eta_h\Phi_R\to\Phi_R
\quad\mbox{in } W^{1,2}(L^2).
$$
By analogous arguments,
$$
\eta_h\Phi_i\to\Phi_i
\quad\mbox{in } W^{1,2}(0,T),\qquad i=1,2.
$$
Extend now the triple $\eta_h{\sf\Phi}_R$ by
reflection at $t=0$ and by zero for $t\ge T$, and
regularize it with respect to $t$ by means of a
Friedrichs mollifier of radius $\delta<h/2$.
Denote the resulting triple by
$$
{\sf\Phi}_{R,h,\delta}
=(\Phi_{R,h,\delta},\Phi_{R,h,\delta,1},
\Phi_{R,h,\delta,2}).
$$
Clearly, the solenoidality and rigid trace conditions
are preserved. Furthermore, the triple is smooth
in $t$, vanishes in a neighborhood of $T$, and
$\Phi_{R,h,\delta}$ is supported in
$\overline B_{2R}$. Thus ${\sf\Phi}_{R,h,\delta}$
belongs to the required class of test functions.
By the properties of the mollifier, for each fixed
$h$, as $\delta\to0$,
$$
\begin{aligned}
\Phi_{R,h,\delta}&\to\eta_h\Phi_R
&&\mbox{in } C([0,T];W^{1,2})\cap L^2(W^{2,2}),\\
\partial_t\Phi_{R,h,\delta}
&\to\partial_t(\eta_h\Phi_R)
&&\mbox{in } L^2(L^2),\\
\Phi_{R,h,\delta,i}&\to\eta_h\Phi_i
&&\mbox{in } W^{1,2}(0,T),\quad i=1,2.
\end{aligned}
$$
Since all the fields involved have support contained
in $\overline B_{2R}$, we also have
$$
\|\R_\omega(\Phi_{R,h,\delta}-\eta_h\Phi_R)\|_{L^2(L^2)}
\le C_R\|\omega\|_{L^2(0,T)}
\|\Phi_{R,h,\delta}-\eta_h\Phi_R\|_
{C([0,T];W^{1,2})}\to0.
$$
Consequently,
$$
{\rm d}_\omega\Phi_{R,h,\delta}
\to {\rm d}_\omega(\eta_h\Phi_R)
\quad\mbox{in } L^2(L^2(\D)).
$$
By the same argument, letting $h\to0$, we have
$$
{\rm d}_\omega(\eta_h\Phi_R)
\to{\rm d}_\omega\Phi_R
\quad\mbox{in } L^2(L^2(\D)).
$$
Thus, letting successively $\delta\to0$ and $h\to0$,
and choosing a suitable diagonal sequence
${\sf\Phi}_{R,n}=(\Phi_{R,n},\Phi_{R,n,1},
\Phi_{R,n,2})$, we obtain
$$
\begin{aligned}
\Phi_{R,n}&\to\Phi_R
&&\mbox{in } C([0,T];W^{1,2}(\D))\cap L^2(W^{2,2}(\D)),\\
{\rm d}_\omega\Phi_{R,n}&\to{\rm d}_\omega\Phi_R
&&\mbox{in } L^2(L^2(\D)),\\
\Phi_{R,n,i}&\to\Phi_i
&&\mbox{in } W^{1,2}(0,T),\quad i=1,2.
\end{aligned}
$$
Finally, letting $R\to\infty$ and taking a further
diagonal sequence, in view of \eqref{graphconv},
the convergence of $\Phi_R$ to $\Phi$ in
$L^2(W^{2,2})$, and the uniform bound of $\Phi_R$
in $L^\infty(W^{1,2}(\D))$, we deduce the desired
properties.
\end{proof}\section{A maximal regularity result for very weak  solutions}
We begin to give the precise definition of very weak solution to the problem \eqref{the_model}. We recall that the space $\mathscr T_\omega(\D_T)$ is defined in \eqref{clast}.
\begin{Definition}\label{def}
Let ${\sf u}_0\in\mathcal H(\D)$ and
$F,M\in L^2(0,T)$.
A triple ${\sf u}=(u,\xi,\omega)$, with
$$
{\sf u}\in L^2(0,T;\mathcal H(\D)),\qquad
u\in L^2(0,T;L^{12/5}(\D_R)),\quad
\mbox{for every } R>R_*,
$$
is called a very weak solution to \eqref{the_model}
if
\begin{equation}\label{distributional}
\begin{aligned}
-\int_0^T
\big(u,{\rm d}_\omega\Phi&+\nu\Delta\Phi
+(u-\xi)\cdot\nabla\Phi\big)\,dt-\int_0^T
\big[m\xi\cdot\dot\Phi_1+
(\I\cdot\omega)\cdot\dot\Phi_2\big]\,dt\\ &+\int_0^T
\big[m(\omega\times\xi)\cdot\Phi_1+(\omega\times(\I\cdot\omega))\cdot\Phi_2\big]\,dt+\int_0^T\int_\Sigma
V\cdot\TT(\Phi,0)\cdot n\,dS\,dt\\
&=({\sf u}_0,{\sf\Phi}(0))_{\mathcal H}
+\int_0^T(F\cdot\Phi_1+M\cdot\Phi_2)\,dt
\end{aligned}
\end{equation}
for all ${\sf\Phi}=(\Phi,\Phi_1,\Phi_2)
\in\mathscr T_\omega(\D_T)$ that are smooth in
time with values in $W^{2,2}(\D)\times\R^6$,
have bounded spatial support and vanish in a
neighborhood of $T$.
\end{Definition}
\begin{Remark}\label{r61}
We observe that all the terms in \eqref{distributional}
are well defined. In fact, the integrals involving
${\rm d}_\omega\Phi$ and $\Delta\Phi$ are finite
since these functions, as well as $u$, belong to
$L^2(L^2)$. Moreover,
$$
\int_0^T |(u,\xi\cdot\nabla\Phi)|\,dt
\le
\|u\|_{L^2(L^2(\D))}
\|\xi\|_{L^2(0,T)}
\|\nabla\Phi\|_{L^\infty(L^2(\D))}.
$$
As for the nonlinear term, choosing $R$ sufficiently
large to contain the spatial support of $\Phi$,
by H\"older's and Sobolev inequalities we have
$$
\int_0^T |(u,u\cdot\nabla\Phi)|\,dt
\le \int_0^T
\|u\|_{12/5,\D_R}^2
\|\nabla\Phi\|_{6,\D_R}\,dt\le C_R\|u\|_{L^2(L^{12/5}(\D_R))}^2
\|\Phi\|_{L^\infty(W^{2,2}(\D_R))}.
$$
The boundary integral is also finite since
$V|_\Sigma\in L^2(0,T;L^2(\Sigma))$ and, by the
trace theorem,
$\TT(\Phi,0)\cdot n\in L^2(0,T;L^2(\Sigma))$.
Finally, the finiteness of the remaining integrals
follows from the fact that
$\xi,\omega,F,M\in L^2(0,T)$ and
$\Phi_1,\Phi_2\in W^{1,2}(0,T)$.
\end{Remark}
\begin{Remark}
It is worth emphasizing that  the assumption
$u\in L^2(L^{12/5}(\D_R))$, for every $R>R_*$,
is {\em automatically satisfied} if $u$ obeys the
Prodi--Serrin condition \eqref{PS1}. Thus, this additional local
integrability requirement is {\em not needed} 
for our regularity result in Theorem \ref{main}.
\end{Remark}
\par
We are now in a position to show the main result of this paper.
\begin{Theorem} Let $u$ be a very weak solution to \eqref{the_model} with ${\sf u}_0\in\mathcal H$. If 
\begin{equation}\label{PS1}
u\in  L^r(0,T;L^s(\D)),\qquad
{2\over r}+{3\over s}=1,\qquad 3<s\leq\infty,
\end{equation} 
then $u$ is in the maximal regularity class.  Namely, for any given $\tau\in (0,T)$,
$$
\begin{gathered}
{\sf u}\in L^\infty(\mathcal H(\D))
          \cap L^2(\mathcal V(\D)),\\
{\sf u}\in L^\infty((\tau, T];\mathcal V(\D)),\ u\in
L^2((\tau,T];W^{2,2}(\D)),\\
\dot\xi,\dot\omega\in L^2(\tau,T),\\
\nabla p, \, {\rm d}_\omega u\in L^2((\tau,T];L^2(\D)),\\
\partial_t u\in L^2((\tau,T];L^2(\D_L))
\quad\text{for every fixed }L,\\
u\in C((0,T];W^{1,2}(\D_L))
\quad\text{for every fixed }L,
\end{gathered}
$$
for a suitable pressure field $p$. Moreover, $(u,p,\xi,\omega)$ satisfy \eqref{the_model} almost everywhere. Finally, 
$$
\lim_{t\to0^+}\|{\sf u}(t)-{\sf u}_0\|_{\mathcal H}=0.
$$
In particular, if ${\sf u}_0\in\mathcal V(\D)$,
the above regularity properties hold with $\tau=0$ and the last one becomes $u\in C([0,T];W^{1,2}(\D_L))$, for every fixed $L$.\label{main}
\end{Theorem}

\begin{proof}
Let ${\sf u}=(u,\xi,\omega)$ be a very weak solution
satisfying the assumptions of the theorem. In \eqref{lin_model},
we take
$$
{\sf v}_0={\sf u}_0,\qquad f=0,\qquad
\mathbb K(t)\cdot z:=\omega(t)\times(\I\cdot z),
\quad z\in\mathbb R^3,
$$
and retain the given force $F$ and torque $M$.
Since all the assumptions of Theorem 4.1 are satisfied,
there exists a solution ${\sf v}=(v,\Psi,\Omega)$ to
\eqref{lin_model}, possessing the regularity properties
listed in \eqref{reg}. We shall show that
${\sf u}={\sf v}$ almost everywhere.

\medskip
\noindent
{\it Distributional formulation for the difference of the
two solutions.}
We begin to show that ${\sf v}$ satisfies the distributional
formulation corresponding to \eqref{lin_model}.
To this end, let $\sfphi=(\Phi,\Phi_1,\Phi_2)$ be a test
function of the class specified in Definition 6.1.
Multiply the equations in \eqref{lin_model} by
$\Phi$, $\Phi_1$ and $\Phi_2$, respectively, integrate
over $(\tau,T)$, for arbitrary $\tau>0$, and add the
resulting relations.
Notice that, since ${\sf u}\in L^2(0,T;\mathcal H(\D))$,
we have
$$
\divv(u-V)=0\quad\mbox{in }\D,\qquad
(u-V)\cdot n=0\quad\mbox{on }\Sigma,
$$
where the last equality is understood in the sense of
normal traces. Consequently, recalling that $\Phi$ has
bounded spatial support, we obtain
$$
((u-V)\cdot\nabla v,\Phi)
=-(v,(u-V)\cdot\nabla\Phi).
$$
This integration by parts is legitimate, in spite of the
lack of regularity of $u$, by applying the above
solenoidality and normal compatibility conditions to the
scalar function $v\cdot\Phi$.
Furthermore, by the property of the triple product,
$$
(\omega\times v,\Phi)=-(v,\omega\times\Phi).
$$
Concerning the term involving the stress tensor, we have
$$
\begin{aligned}
(\divv\TT(v,p),\Phi)
={}&-2\nu(\DD(v),\DD(\Phi))
+\int_\Sigma \Phi\cdot\TT(v,p)\cdot n\,dS\\
={}&(v,\nu\Delta\Phi)
-\int_\Sigma(\Psi+\Omega\times x)
             \cdot\TT(\Phi,0)\cdot n\,dS+\int_\Sigma \Phi\cdot\TT(v,p)\cdot n\,dS.
\end{aligned}
$$
Here, we have used the solenoidality of both $v$ and $\Phi$
and the boundary condition $v|_\Sigma=\Psi+\Omega\times x$.
Since
$$
\Phi|_\Sigma=\Phi_1+\Phi_2\times x,
$$
the last boundary integral cancels with the corresponding
terms arising from the equations for the linear and angular
momenta of the body.
Thus, integrating also by parts with respect to time and
recalling the definition of ${\rm d}_\omega$, we obtain
\begin{equation}\label{dist-tau}
\begin{aligned}
-\int_\tau^T
(v,{\rm d}_\omega\Phi+\nu\Delta\Phi
+&(u-\xi)\cdot\nabla\Phi)\,dt-\int_\tau^T
\left[m\Psi\cdot\dot\Phi_1
+(\I\cdot\Omega)\cdot\dot\Phi_2\right]\,dt\\
&+\int_\tau^T
\left[m(\omega\times\Psi)\cdot\Phi_1
+(\mathbb K\cdot\Omega)\cdot\Phi_2\right]\,dt
+\int_\tau^T\int_\Sigma
(\Psi+\Omega\times x)\cdot\TT(\Phi,0)\cdot n\,dS\,dt\\
&=({\sf v}(\tau),{\sf\Phi}(\tau))_{\mathcal H}
+\int_\tau^T(F\cdot\Phi_1+M\cdot\Phi_2)\,dt,
\end{aligned}
\end{equation}
where we have used the fact that ${\sf\Phi}$ vanishes
in a neighborhood of $T$.
We may now let $\tau\to0$ in \eqref{dist-tau} and obtain the same relation with $\tau=0$.
In fact, it is easy to show that all the integrands on both sides of
\eqref{dist-tau} belong to $L^1(0,T)$.
In particular, as $r\geq 2$, the integrability of the
convective term follows from
$$
\int_0^T |(v,u\cdot\nabla\Phi)|\,dt
\leq
\|v\|_{L^2(L^2)}
\|u\cdot\nabla\Phi\|_{L^2(L^2)}\leq C\|v\|_{L^2(L^2)}
\|u\|_{L^r(L^s)}
\|\Phi\|_{L^\infty(W^{2,2})},
$$
where $C$ may depend on $T$. The integrability of the
remaining terms follows from arguments analogous to those
in Remark \ref{r61}. Moreover, by Theorem \ref{regularity theorem},
$$
\lim_{\tau\to0^+}
\|{\sf v}(\tau)-{\sf u}_0\|_{\mathcal H}=0.
$$
Consequently, by the continuity of ${\sf\Phi}$ with
values in $\mathcal H$,
$$
\lim_{\tau\to0^+}
({\sf v}(\tau),{\sf\Phi}(\tau))_{\mathcal H}
=({\sf u}_0,{\sf\Phi}(0))_{\mathcal H}.
$$
Thus,  we conclude
that ${\sf v}$ satisfies the distributional formulation
corresponding to \eqref{lin_model}, with initial data
${\sf u}_0$.
Subtracting this formulation from that satisfied by
${\sf u}$, and setting 
$$
{\sf w}:={\sf u}-{\sf v}=(w,w_1,w_2),\qquad
W:=w_1+w_2\times x.
$$
we obtain
\begin{equation}\label{weak-difference}
\begin{aligned}
-\int_0^T
(w,{\rm d}_\omega\Phi+\nu\Delta\Phi
            &+(u-\xi)\cdot\nabla\Phi)\,dt-\int_0^T\left[
mw_1\cdot\dot\Phi_1+
(\I\cdot w_2)\cdot\dot\Phi_2
\right]\,dt\\
&+\int_0^T\left[
m(\omega\times w_1)\cdot\Phi_1+
(\mathbb K\cdot w_2)\cdot\Phi_2
\right]\,dt+\int_0^T\int_\Sigma
W\cdot\TT(\Phi,0)\cdot n\,dS\,dt=0,
\end{aligned}
\end{equation}
for all test functions specified in Definition \ref{def}.

\medskip
\noindent
{\it Extension of \eqref{weak-difference} to
$\mathscr T_\omega(\D_T)$.}
We next show that \eqref{weak-difference} holds for every
$\sfphi\in\mathscr T_\omega(\D_T)$.
By Lemma 5.2, there exists a sequence of admissible test
functions $\sfphi_n=(\Phi_n,\Phi_{n,1},\Phi_{n,2})$ such
that
$$
\begin{gathered}
\Phi_n\to\Phi\quad\mbox{in }L^2(W^{2,2}),\\
{\rm d}_\omega\Phi_n\to{\rm d}_\omega\Phi
\quad\mbox{in }L^2(L^2),\\
\Phi_{n,i}\to\Phi_i\quad\mbox{in }W^{1,2}(0,T),
\qquad i=1,2,
\end{gathered}
$$
and, moreover,
$$
\sup_n\|\Phi_n\|_{L^\infty(W^{1,2})}<\infty.
$$
We shall pass to the limit as $n\to\infty$ in
\eqref{weak-difference}, with $\sfphi$ replaced by
$\sfphi_n$.
In view of the above convergence properties and the fact
that $w\in L^2(L^2)$, we readily obtain
$$
\int_0^T
(w,{\rm d}_\omega\Phi_n+\nu\Delta\Phi_n)\,dt
\to
\int_0^T
(w,{\rm d}_\omega\Phi+\nu\Delta\Phi)\,dt.
$$
Also, since $w_1,w_2,\omega\in L^2(0,T)$ and
$\mathbb K\in L^2(0,T)$, and since
$$
W^{1,2}(0,T)\hookrightarrow C([0,T]),
$$
all the integrals involving the rigid components of
$\sfphi_n$ converge to the corresponding integrals
involving $\sfphi$.
As for the surface integral, by the trace theorem,
$$
\TT(\Phi_n-\Phi,0)\cdot n\to0
\quad\mbox{in }L^2(0,T;L^2(\Sigma)).
$$
Since $W|_\Sigma\in L^2(0,T;L^2(\Sigma))$, we also have
$$
\int_0^T\int_\Sigma
W\cdot\TT(\Phi_n-\Phi,0)\cdot n\,dS\,dt\to0.
$$
It remains to investigate the convergence of the
convective term. Set $\varphi_n:=\Phi_n-\Phi$.
It suffices to show that
\begin{equation}\label{convective-limit}
\|(u-\xi)\cdot\nabla\varphi_n\|_{L^2(L^2)}
\to0.
\end{equation}
We first observe that, possibly by selecting a
subsequence,
$$
\|\varphi_n(t)\|_{1,2}\to0
\quad\mbox{for a.e. }t\in(0,T),
\qquad
\sup_n\|\varphi_n\|_{L^\infty(W^{1,2})}<\infty.
$$
Consequently, since $\xi\in L^2(0,T)$, by dominated
convergence we have
$$
\|\xi\cdot\nabla\varphi_n\|_{L^2(L^2)}^2
\leq\int_0^T|\xi(t)|^2\|\nabla\varphi_n(t)\|_2^2\,dt
\to0.
$$
Concerning the term involving $u$, let first $s<\infty$.
By H\"older's inequality and the Gagliardo--Nirenberg
inequality, setting $\theta=3/s$, we obtain
$$
\|u\cdot\nabla\varphi_n\|_2
\leq\|u\|_s
       \|\nabla\varphi_n\|_{\frac{2s}{s-2}}\leq C\|u\|_s
       \|\varphi_n\|_{1,2}^{1-\theta}
       \|\varphi_n\|_{2,2}^{\theta}.
$$
By H\"older's inequality in time, recalling that
$2/r+\theta=1$, we thus infer
$$
\|u\cdot\nabla\varphi_n\|_{L^2(L^2)}
\leq
C\|u\|_{L^r(L^s)}
\|\varphi_n\|_{L^\infty(W^{1,2})}^{1-\theta}
\|\varphi_n\|_{L^2(W^{2,2})}^{\theta}
\to0.
$$
In the case $s=\infty$, we have $r=2$, and the same
conclusion follows by dominated convergence from
$$
\|u\cdot\nabla\varphi_n\|_{L^2(L^2)}^2
\leq
\int_0^T\|u(t)\|_\infty^2
\|\nabla\varphi_n(t)\|_2^2\,dt.
$$
This proves \eqref{convective-limit}. Since
$w\in L^2(L^2)$, we conclude that
$$
\int_0^T(w,(u-\xi)\cdot\nabla\varphi_n)\,dt\to0.
$$
We have thus shown that \eqref{weak-difference} holds
for all $\sfphi\in\mathcal T_\omega(\D_T)$.

\medskip
\noindent
{\it The adjoint problem.}
Let $g\in C_0^\infty(\D_T)$ and
$G_1,G_2\in C_0^\infty(0,T)$ be arbitrary vector fields.
Consider the following backward-in-time problem for
the unknowns $\Phi,\Pi,\Phi_1,\Phi_2$:
\begin{equation}\label{adjoint}
\left\{
\begin{aligned}
-\partial_t\Phi
&=\divv\TT(\Phi,\Pi)
 +(u-V)\cdot\nabla\Phi+\omega\times\Phi+g,
 &&\text{in }\D_T,\\
\divv\Phi&=0,
 &&\text{in }\D_T,\\
\Phi|_\Sigma&=\Phi_1+\Phi_2\times x,\\
\Phi&\to0\quad\text{as }|x|\to\infty,\\
-m\dot\Phi_1-m\omega\times\Phi_1
&=-\int_\Sigma\TT(\Phi,\Pi)\cdot n\,dS+G_1,\\
-\I\cdot\dot\Phi_2+\mathbb K^\top\cdot\Phi_2
&=-\int_\Sigma x\times\TT(\Phi,\Pi)\cdot n\,dS+G_2,\\
(\Phi,\Phi_1,\Phi_2)(T)&=(0,0,0).
\end{aligned}
\right.
\end{equation}
Notice that
$$
\mathbb K^\top\cdot z=-\I\cdot(\omega\times z).
$$
Setting
$$
\widehat\Phi(t)=\Phi(T-t),\qquad
\widehat\Pi(t)=\Pi(T-t),\qquad
\widehat\Phi_i(t)=\Phi_i(T-t),\quad i=1,2,
$$
problem \eqref{adjoint} is transformed into a problem
of the type \eqref{lin_model}, with prescribed
coefficients
$$
\begin{gathered}
\widehat u(t)=-u(T-t),\qquad
\widehat\xi(t)=-\xi(T-t),\qquad
\widehat\omega(t)=-\omega(T-t),\\
\widehat{\mathbb K}(t)=\mathbb K^\top(T-t),
\end{gathered}
$$
and with data
$$
\widehat f(t)=g(T-t),\qquad
\widehat F(t)=G_1(T-t),\qquad
\widehat M(t)=G_2(T-t).
$$
Clearly, all the assumptions of Theorem \ref{regularity theorem} are
satisfied. Moreover, since the initial data of the
transformed problem are zero and thus belong to
$\mathcal V(\D)$, the solution enjoys the unweighted
regularity properties of Theorem \ref{regularity theorem}.
Returning to the original time variable, and observing
that
$$
{\rm d}_{\widehat\omega}\widehat\Phi(t)
=-({\rm d}_\omega\Phi)(T-t),
$$
we infer that
$$
\begin{gathered}
\Phi\in L^\infty(W^{1,2})\cap L^2(W^{2,2}),\\
\Phi_1,\Phi_2\in W^{1,2}(0,T),\\
{\rm d}_\omega\Phi,\ \nabla\Pi\in L^2(L^2).
\end{gathered}
$$
In particular,
$$
\sfphi=(\Phi,\Phi_1,\Phi_2)
\in\mathcal T_\omega(\D_T).
$$
Consequently, we may use the solution of
\eqref{adjoint} in \eqref{weak-difference}.

\medskip
\noindent
{\it Coincidence of ${\sf u}$ and ${\sf v}$.}
Recalling the definition of ${\rm d}_\omega$,
the equations in \eqref{adjoint} can be written in
the form
$$
\begin{aligned}
-{\rm d}_\omega\Phi-\nu\Delta\Phi
 -(u-\xi)\cdot\nabla\Phi
&=g-\nabla\Pi,\\
-m\dot\Phi_1-m\omega\times\Phi_1
&=G_1-\int_\Sigma\TT(\Phi,\Pi)\cdot n\,dS,\\
-\I\cdot\dot\Phi_2+\mathbb K^\top\cdot\Phi_2
&=G_2-\int_\Sigma x\times\TT(\Phi,\Pi)\cdot n\,dS.
\end{aligned}
$$
Substituting these relations into
\eqref{weak-difference} and taking into account that
$$
m(\omega\times w_1)\cdot\Phi_1
=-mw_1\cdot(\omega\times\Phi_1),\quad
(\mathbb K\cdot w_2)\cdot\Phi_2
=w_2\cdot(\mathbb K^\top\cdot\Phi_2),
$$
we deduce
$$\begin{aligned}
\int_0^T
\bigl[(w,g)+w_1\cdot G_1+w_2\cdot G_2\bigr]\,dt&-\int_0^T(w,\nabla\Pi)\,dt\\
&-\int_0^T\int_\Sigma
W\cdot\TT(\Phi,\Pi)\cdot n\,dS\,dt+\int_0^T\int_\Sigma
W\cdot\TT(\Phi,0)\cdot n\,dS\,dt=0.
\end{aligned}
$$
Since
$$
\TT(\Phi,0)-\TT(\Phi,\Pi)=\Pi\,\mathbb I,
$$
this relation becomes
\begin{equation}\label{duality-final}
\int_0^T
\left[(w,g)+w_1\cdot G_1+w_2\cdot G_2\right]\,dt-\int_0^T(w,\nabla\Pi)\,dt
+\int_0^T\int_\Sigma\Pi W\cdot n\,dS\,dt=0.
\end{equation}
We now show that the last two integrals in \eqref{duality-final}
cancel each other. Since $\mathcal C(\mathcal D)$ is dense
in $\mathcal H(\mathcal D)$, for almost every fixed
$t\in(0,T)$ there exists a sequence
$\{{\sf z}_j\}\subset\mathcal C(\mathcal D)$
converging to ${\sf w}(t)$ in the norm of
$\mathcal H(\mathcal D)$. By the properties of
$\mathcal C(\mathcal D)$, we have
\[
(z_j,\nabla\Pi)
=\int_\Sigma\Pi(z_{j,1}+z_{j,2}\times x)\cdot n\,dS.
\]
Passing to the limit as $j\to\infty$, and using
$\nabla\Pi\in L^2(\mathcal D)$ and the local regularity
of $\Pi$, we obtain
$$
(w,\nabla\Pi)=\int_\Sigma\Pi\, W\cdot n\,dS,
$$
which proves the claimed cancellation.
In view of  the latter,
\eqref{duality-final} reduces to
$$
\int_0^T\left[
(w,g)+w_1\cdot G_1+w_2\cdot G_2
\right]\,dt=0.
$$
From the arbitrariness of $g$, $G_1$ and $G_2$,
we conclude that
$$
w=0\quad\mbox{a.e. in }\D_T,\qquad
w_1=w_2=0\quad\mbox{a.e. in }(0,T).
$$
Thus,
$$
{\sf u}={\sf v}\quad\mbox{almost everywhere},
$$
and all the regularity properties of ${\sf v}$
established in Theorem \ref{regularity theorem} are also enjoyed by
${\sf u}$. Finally, recalling the choice of
$\mathbb K$, we immediately deduce that
$(u,p,\xi,\omega)$ satisfies the original nonlinear
system \textup{(2.1)} almost everywhere.
The theorem is proved.
\end{proof}

\end{document}